\documentclass[12pt]{amsart}
\usepackage{graphicx} 
\usepackage{soul} 
\usepackage{amscd,amssymb,mathtools}
\usepackage[arrow,matrix,graph,frame,poly,arc,tips]{xy}
\usepackage[dvipsnames]{xcolor}
\usepackage{graphicx}
\usepackage{calrsfs}
\usepackage[labelfont=rm]{subcaption}
\usepackage{tikz-cd} 
\usepackage{tikz}
\usetikzlibrary{decorations.markings}
\usetikzlibrary{shapes}
\usetikzlibrary{backgrounds}
\usetikzlibrary{calc}
\usetikzlibrary{shapes.misc, positioning}
\usepackage{mdwlist}
\usepackage{xfrac}
\DeclareCaptionSubType*{figure}

\usepackage{multirow}
\usepackage{enumerate}
\usepackage{verbatim}
\usepackage{comment}
\usepackage{todonotes}

  \usepackage{hyperref}

    \newcommand\ba{\begin{align*}}
    \newcommand\ea{\end{align*}}
    \newcommand\be{\begin{enumerate}}
    \newcommand\ee{\end{enumerate}}
    \newcommand\bpf{\begin{proof}}
    \newcommand\epf{\end{proof}}
    \newcommand\bpp{\begin{prop}}
    \newcommand\epp{\end{prop}}
    \newcommand\bpb{\begin{prob}}
    \newcommand\epb{\end{prob}}
    \newcommand\bd{\begin{defn}}
    \newcommand\ed{\end{defn}}
    \newcommand\bh{\begin{hint}}
    \newcommand\eh{\end{hint}}

    \newcommand\fg{\mathfrak{g}}

    \newcommand\N{\mathbb{N}}

    \newcommand\R{\mathbb{R}}
    
    \newcommand\Q{\mathbb{Q}}
    
    \newcommand\Z{\mathbb{Z}}

    \newcommand\FF{\mathcal{F}}

    \newcommand\wap{\omega_{\mathrm{WP}}}
    \newcommand\TT{\mathcal{T}}

    \newcommand\Mod{\operatorname{Mod}}

    \DeclareMathOperator\Sp{Sp}

\def\thetitle{Simultaneous linearity of right-angled Artin subgroups of mapping class groups}

     \theoremstyle{plain}
    
    \newtheorem{thm}{Theorem}[section]
    
    \newtheorem{lemma}[thm]{Lemma}
    \newtheorem{cor}[thm]{Corollary}
    \newtheorem{prop}[thm]{Proposition}

    \newtheorem*{claim*}{Claim}

    \theoremstyle{remark}

    \theoremstyle{definition}
    \newtheorem{defn}[thm]{Definition}
    \newtheorem{prob}{Problem}[section]

\begin{document}
\title\thetitle
    \date{\today}


    \author[T. Koberda]{Thomas Koberda}
    \address{Department of Mathematics, University of Virginia, Charlottesville, VA 22904-4137, USA}
    \email{thomas.koberda@gmail.com}
    \urladdr{https://sites.google.com/view/koberdat}

\begin{abstract}
   Let $S$ denote an orientable surface of genus $g$ with $n$ punctures, let $\xi=\xi(S)=3g-3+n$, and let $X=X(S)$ denote the curve graph of $S$. We prove that the infinitely generated right-angled Artin group $A(X)$ admits a faithful representation into the symplectic group $\Sp_{2\xi}(\R)$; among representations where vertices of $X$ act by transvections, this representation's dimension is optimal. The proof uses the Weil--Petersson symplectic form on the Teichm\"uller space of $S$. As a consequence of the proof methods, we give a general characterization of linearity of right-angled Artin groups on countable graphs.
\end{abstract}

 \maketitle

\section{Introduction}

Let $S$ be an orientable surface of genus $g\geq 0$ and $n\geq 0$ punctures. Aside from some low-genus cases, it is a well-known, longstanding, and very difficult open problem to determine whether or not the mapping class group $\Mod(S)$ admits a faithful, finite-dimensional linear representation over $\R$.

This note investigates an erstwhile approach to disproving the linearity of mapping class groups, by investigating right-angled Artin subgroups of mapping class groups. Here, a \emph{right-angled Artin group} on an arbitrary (simplicial) graph $X$ is the group which has one generator for every vertex of $X$, and where two generators commute if they are adjacent in $X$. In the literature, it is typical to assume that $X$ is a finite graph, though in this note we explicitly allow $X$ to be infinite. In the sequel, adjacency comparisons are between distinct vertices unless otherwise noted.

The curve graph $X=X(S)$ is the graph whose vertices are isotopy classes of essential, nonperipheral, simple closed curves, and whose adjacency relation is disjoint realizability. The structure of (finitely generated) right-angled Artin subgroups of mapping class groups has been studied extensively in the literature, and is known to be largely controlled by the structure of $X$; see~\cite{KoberdaRAAG,CLM}. If $Y$ is a finite subgraph of $X$ then $A(Y)$ can be realized as a subgroup of $\Mod(S)$, where each vertex of $Y$ is taken to a sufficiently high power of a Dehn twist about the corresponding curve. Conversely, if $A(Y)$ is a finitely generated right-angled Artin subgroup of $\Mod(S)$ then $Y$ need not necessarily be realized as a subgraph of $X$ ~\cite{KKFiniteSubgraphs}, though it is a subgraph of the \emph{clique graph} $X_k$ of $X$; this is the graph whose vertices are complete subgraphs on at least one vertex of $X$, and two vertices are adjacent in $X_k$ if the corresponding union of cliques in $X$ again spans a clique in $X$; see~\cite{KKObstruction,KKEmbedability,KKGeometry,FarbMargalit}.

A previous approach to proving nonlinearity of $\Mod(S)$ that had been attempted by the author (as well as others) was to show that for $S$ sufficiently complicated, the right-angled Artin subgroups of $\Mod(S)$ could not all simultaneously admit a faithful linear representation of a fixed dimension. Were this the case, nonlinearity of $\Mod(S)$ would follow immediately.

Let $A$ denote an invertible matrix over a field. We say that $A$ is a \emph{transvection} if $A-I$ has rank one and squares to the zero map. A representation of a right-angled Artin group $A(X)$, with $X$ viewed as a fixed generating set of $A(X)$, is \emph{transvectional} if every vertex of $X$ acts by a transvection.
In this note, we show:

\begin{thm}\label{thm:main}
    Let $S$ be an orientable surface of genus $g$ with $n$ punctures. Let:
    \begin{enumerate}
        \item $X$ denote the curve graph of $S$;
        \item $X_k$ denote the clique graph of $X$;
        \item $\xi=3g-3+n\geq 1$.
    \end{enumerate}
    Then $A(X_k)$ admits a faithful transvectional representation into $\Sp_{2\xi}(\R)$. The dimension $2\xi$ is optimal for transvectional representations of both $A(X_k)$ and $A(X)$, and the optimal bound is realized by a real symplectic transvectional representation.
\end{thm}

The following consequence is immediate.

\begin{cor}
    Let $S$ be a surface as in Theorem~\ref{thm:main} and let $A(\Gamma)\leq\Mod(S)$ be a finitely generated right-angled Artin subgroup of the mapping class group of $S$. Then $A(\Gamma)$ admits a faithful transvectional symplectic representation in $\Sp_{2\xi(S)}(\R)$.
\end{cor}

We remark that the construction of the representation requires several non-canonical choices and is therefore not equivariant under the action of $\Mod(S)$ on $X$; in particular, Theorem~\ref{thm:main} does not furnish a faithful linear representation of $\Mod(S)$.

Theorem~\ref{thm:main} is a reflection of two general facts about linear representations of right-angled Artin groups and about symplectic manifolds, which we note here. Let $\fg$ be a finite-dimensional real Lie algebra and let $X\subseteq\fg$. We let the \emph{commutation graph} of $X$ be the graph whose vertices are elements $x\in X$ and where $x$ and $y$ are adjacent if $[x,y]=0$. We will abuse notation and identify $X$ with its commutation graph.

If $(V,\omega)$ is a finite-dimensional symplectic vector space over $\R$, we write $\mathfrak h(V)$ for the \emph{Heisenberg Lie algebra} of $V$. As a vector space, $\mathfrak h(V)=V\oplus\R$. The Lie bracket is given by choosing a nonzero vector $z\in\R$ and defining \[[(v,tz),(w,sz)]=\omega(v,w)z.\]

\begin{thm}\label{thm:linear-general}
    Let $X$ be a countable graph and let $A(X)$ be its right-angled Artin group. The following are equivalent:
    \begin{enumerate}
        \item $A(X)$ admits a faithful finite-dimensional linear representation over $\R$.
        \item $X$ is realizable as the commutation graph in a finite-dimensional real Lie algebra.
        \item $X$ is realizable as the commutation graph in a finite-dimensional real Heisenberg Lie algebra.
        \item $A(X)$ admits a faithful finite-dimensional transvectional symplectic representation.
    \end{enumerate}
\end{thm}

Right-angled Artin groups on finite graphs are known to be linear; see~\cite{DavisJanuszkiewicz}. Linearity of graph products of general linear groups over finite graphs was investigated in~\cite{BerlaiNuez}; the methods of this latter paper are similar to the ones we use in the proof of Lemma~\ref{lem:trans} below. In Theorem~\ref{thm:linear-general}, we do not get an explicit optimal dimensional control; see~\cite{MinimumSkewRank}, though one can easily extract an optimal dimensional control for faithful transvectional symplectic representations from the proof.

Let $(M,\omega)$ be an analytic symplectic manifold, and let $\FF=\{f_i\}_{i\in \N}$ be a countable collection of real analytic functions on $M$. We build the commutation graph $X(\FF)$ by declaring the adjacency relation to be identical vanishing of the Poisson bracket. We write $A(\FF)$ for the right-angled Artin group on $X(\FF)$.

\begin{thm}\label{thm:poisson}
    Let $(M,\omega)$ be a connected analytic symplectic manifold of dimension $2n$, and let $\FF=\{f_i\}_{i\in \N}$ be a countable collection of nonconstant real analytic functions on $M$. Then the right-angled Artin group $A(\FF)$ admits a faithful transvectional representation into $\Sp_{2n}(\R)$.
\end{thm}

The linearity of the right-angled Artin group on the curve graph of a surface is a consequence of Theorem~\ref{thm:poisson}, by letting $(M,\omega)=(\TT(S),\wap)$ and setting $\FF$ to be the simple curve length functions. The relationship between Poisson commutation of length functions and disjointness of simple closed curves is classical, and underlies Goldman's characterization of commuting curves in the Goldman Lie Algebra; see~\cite{Goldman}.

\section{Transvectional representations of right-angled Artin groups}

Let $(V,\omega)$ denote a finite-dimensional real symplectic vector space, and let $X$ be an arbitrary countable graph. An \emph{$X$--adapted subset} of $V$ is a function from the vertices of $X$ to nonzero vectors in $V$, written $x\mapsto v_x$, such that $\omega(v_x,v_y)\neq 0$ if and only if $x$ and $y$ are nonadjacent in $X$.

\begin{lemma}\label{lem:trans}
    Suppose $X$ is a countable graph and $(V,\omega)$ is a finite dimensional real symplectic vector space. Suppose that there exists a $X$--adapted subset of $V$. Then there exists a subset $\{t_x\}_{x\in X}\subseteq\R$ and a faithful homomorphism
    \[\rho\colon A(X)\longrightarrow \Sp(V)\] given by $x\mapsto I+t_xP_x$, where $P_x(z)=\omega(v_x,z)v_x$.
\end{lemma}

Note that the representation furnished by Lemma~\ref{lem:trans} is transvectional, since $P_x^2=0$. Note moreover that if $x$ and $y$ are adjacent in $X$ then $P_xP_y=P_yP_x$. Thus, we obtain a well-defined representation $A(X)\longrightarrow\Sp(V)$, and the content of the lemma is the injectivity. As a matter of terminology, we call the vector $v_x$ the \emph{symplectic direction} of $x$.

\begin{proof}[Proof of Lemma~\ref{lem:trans}]
    Note first that for any integer $m$ and any vertex $x$, we have $(I+t_xP_x)^m=I+mt_xP_x$. If $x$ and $y$ are adjacent in $X$ then $P_xP_y(z)=\omega(v_x,v_y)\omega(v_y,z)v_x$.

    For an arbitrary linear endomorphism $B$, we can compute \[P_xBP_x(z)=\omega(v_x,z)P_x(Bv_x)=\omega(v_x,z)\omega(v_x,Bv_x)v_x=\omega(v_x,Bv_x)P_x(z),\] so that $P_xBP_x=\omega(v_x,Bv_x)P_x$.

    Now, let $w\in A(X)$, which we express as a product $x_1^{n_1}\cdots x_m^{n_m}$, so that \[\rho(w)=\prod_{k=1}^m(I+n_kt_{x_k}P_{x_k}),\] where each $t_{x_k}$ is viewed as an indeterminate, to be substituted with a real number to be chosen later. Each power of $x_i$ occurring is a \emph{syllable} of $w$, and we assume all exponents are chosen maximally; that this can be done is a standard fact about right-angled Artin groups.

    Suppose that $w$ is reduced and expressed as a minimal product of syllables, that $x$ is a vertex of $X$, and that $w$ contains a syllable consisting of a nonzero power of a vertex that is  not adjacent to $x$. We claim that the polynomial (in the indeterminates) $F_{x,w}=\omega(v_x,\rho(w)v_x))$ is not identically the zero polynomial. Once we establish the claim, the faithfulness of $\rho$ will follow fairly easily.

    We prove the claim by induction on the number of syllables of $w$. When $w$ has just one syllable, it is just a nonzero power $y^m$ of some $y$ that is not adjacent to (and distinct from) $x$. From our earlier calculations, we see \[F_{x,w}=\omega(v_x,(I+mt_yP_y)v_x)=-mt_y\omega(v_x,v_y)^2,\] which is a nonzero polynomial. In general, consider a vertex $y$ occurring in $w$ that is not adjacent to $x$, and write $w=w_0y^{m_1}w_1\cdots y^{m_\ell}w_\ell$, where this word is reduced and written as a minimal product of syllables, where $\ell\geq 1$ and where $y$ does not occur in any $w_i$. Let $B_i=\rho(w_i)$, so that \[\rho(w)=B_0(I+m_1t_yP_y)B_1\cdots (I+m_\ell t_yP_y)B_\ell.\] Observe that the largest power of $t_y$ occurring is $\ell$, and it arises from taking the nonidentity summand of $\rho(y)$ in each factor. The $t_y^{\ell}$ matrix coefficient of $\rho(w)$ is then \[\prod _{i=1}^\ell m_iB_0P_y\cdots P_yB_\ell.\] From the computations above, this expression simplifies to
    \[\prod _{i=1}^\ell m_i\prod _{i=1}^{\ell-1}\omega(v_y,B_iv_y)B_0P_yB_\ell.\] It follows that the $t_y^{\ell}$-coefficient of $F_{x,w}$ is \[\prod _{i=1}^\ell m_i\omega(v_x,B_0v_y)\prod _{i=1}^{\ell-1}\omega(v_y,B_iv_y)\omega(v_y,B_{\ell}v_x).\] To see that this expression is a nonzero polynomial, it suffices to show that each term with the form $\omega$ is a nonzero polynomial. For the first and last, we may set all the indeterminates other that $t_y$ equal to zero, which makes $B_0$ and $B_\ell$ both the identity. Since $\omega(v_y,v_x)\neq 0$, those factors are both nonzero. For the remaining terms, note that each $w_i$ must contain a vertex generator that is not adjacent to $y$, since otherwise we could decrease the number of syllables of $w$. Each $w_i$ has fewer syllables than $w$, so by the inductive hypothesis $\omega(v_y,B_iv_y)$ is a nonzero polynomial for each $i$.

    To complete the proof, let $y$ be any vertex generator occurring in a nontrivial word $w\in A(X)$, and decompose $w=w_0y^{m_1}w_1\cdots y^{m_\ell}w_\ell$. Writing $B_i=\rho(w_i)$ as before, the $t_y^{\ell}$-coefficient of $\rho(w)$ is \[\prod _{i=1}^\ell m_i\prod _{i=1}^{\ell-1}\omega(v_y,B_iv_y)B_0P_yB_\ell.\] The matrix $B_0P_yB_\ell$ is nonzero because $B_0$ and $B_{\ell}$ are invertible and $P_y$ is nonzero. All the scalar factors in the expression for $\rho(w)$ are nonzero polynomials, by the claim. To get the faithfulness of $\rho$ into $\Sp(V)$, let $L$ be the extension of $\Q$ generated by the coefficients of the symplectic form $\omega$ in a fixed basis for $V$ and the coefficients of the vectors $\{v_x\}_{x\in X}$. This is a field of countable transcendence degree over $\Q$, and so we may choose $\{t_x\}_{x\in X}$ to be algebraically independent over $L$. With these choices, we obtain that $\rho(w)$ is not the identity whenever $w$ is nontrivial, as desired.
\end{proof}

We remark that Lemma~\ref{lem:trans} is completely general; for Theorem~\ref{thm:main}, the remaining difficulty is to find $(V,\omega)$.

The core of the proof of Theorem~\ref{thm:linear-general} is almost identical to that of Lemma~\ref{lem:trans}, with the correct setup. Let $\fg$ be a finite-dimensional real Lie algebra and let $X\subseteq\fg$ be a countable subset, identified with the vertices of its commutation graph. For a nonzero $\mu\in\fg^*$, let $B_{\mu}(x,y)=\mu([x,y])$; this is a standard construction of an alternating bilinear form on $\fg$. If $x,y\in X$ are non-adjacent then there is a $\mu\in\fg^*$ that does not vanish on $[x,y]$; in particular, the equation $B_{\mu}(x,y)=0$ defines a proper hyperplane inside of $\fg^*$. Since $X$ is countable, the Baire Category Theorem allows one to choose a $\mu\in\fg^*$ such that $B_{\mu}(x,y)=0$ if and only if $x$ and $y$ are adjacent. Let $V$ be the quotient of $\fg$ by the radical of $B_{\mu}$; if $V\neq 0$ then $B_{\mu}$ descends to a nondegenerate symplectic form $\omega$ on $V$; this is the Kirillov--Kostant--Souriau construction of a symplectic form on the coadjoint orbit through $\mu$. See~\cite{Cannas,Kirillov}.

\begin{proof}[Proof of Theorem~\ref{thm:linear-general}]
    Suppose $A(X)$ is linear over $\R$. Then sending each vertex $x\in X$ to the matrix $M_x$ in a faithful linear representation over $\R$ realizes $X$ as the commutation graph of a countable subset of a real Lie algebra. Applying the construction above furnishes a finite-dimensional symplectic vector space $(V,\omega)$ such that the images $\overline x,\overline y$ of $x,y\in X$ satisfy $\omega(\overline x,\overline y)=0$ if and only if $x$ and $y$ are adjacent.

    The map $x\mapsto \overline x$ need not be injective, in general. It is possible that a nonzero vector in $X$ is sent to the zero vector in $V$, and it is possible that two distinct vertices $x,y\in X$ can become identified in $V$; in the former case, if $\overline x=0$ then $x$ is adjacent to every other vertex of $V$. In the latter case, it is necessarily true that $x$ and $y$ are adjacent to each other and for all $z\in X\setminus \{x,y\}$, we have $x$ is adjacent to $z$ if and only if $y$ is adjacent to $z$.

    We let $W=V\oplus\R^2$, and we extend $\omega$ to $W$ by taking a direct sum with the standard symplectic form on $\R^2$. We can now easily find an $X$--adapted subset of $W$; if $S\subseteq X$ is mapped to $\overline x\neq 0$, then we simply send elements of $S$ to distinct nonzero multiples of $\overline x$, which is possible since $X$ is countable. If $\overline x=0$ then we send elements of $S$ to distinct nonzero multiples of a fixed vector in the $\R^2$--summand of $W$. By Lemma~\ref{lem:trans}, $A(X)$ admits a faithful finite-dimensional transvectional symplectic representation, and in particular linear.

    The equivalence with $X$ being realized as the commutation graph in a finite-dimensional real Heisenberg Lie algebra is immediate, since we take the $X$--adapted subset of $W$ we have already constructed and use $\mathfrak h(W)$.
\end{proof}

\section{Weil--Petersson and Poisson geometry}

For $S$ a surface and $X$ its curve graph as above, we will apply Lemma~\ref{lem:trans} to the tangent space of a suitably chosen point in the Teichm\"uller space $\mathcal T(S)$ of $S$, equipped with the Weil--Petersson form $\wap$; all results we use can be found in~\cite{WolpertFN,WolpertSymplectic,WolpertWP}. The space $(V,\omega)$ will be the tangent space $T_p\TT(S)$ for a suitably chosen point $p\in\TT(S)$. Here, we emphasize that the representation of $A(X)$ on $(V,\omega)$ is abstract and does not arise from an action of $\Mod(S)$ on $\TT(S)$.

Let $P=\{c_1,\ldots,c_{\xi(S)}\}$ be curves in a pants decomposition of $S$. As is standard, $P$ gives rise to a parametrization of $\TT(S)$ via Fenchel--Nielsen coordinates, recording the lengths $\ell_i=\ell(c_i)\in\R_{>0}$ and twist parameter $\tau_i=\tau(c_i)\in\R$ for all $i$. A fundamental result of Wolpert shows that up to a suitable normalization, \[\wap=\sum_i d\ell_i\wedge d\tau_i\] is a global expression for $\wap$, independently of $P$; cf.~\cite{KawazumiWP}.

Let $\alpha$ be a simple closed curve on $S$, which we may then extend to a pants decomposition $P$ of $S$, and write $v_{\alpha}=\partial/\partial\tau_{\alpha}$. If $u$ is an arbitrary tangent vector to $\TT(S)$, we may evaluate \[\wap(v_{\alpha},u)=\sum_i d\ell_i(v_{\alpha})d\tau_i(u)-\sum_i d\tau_i(v_{\alpha})d\ell_i(u)=-d\ell_{\alpha}(u),\] where here $\alpha$ is identified with one of the indices of curves occurring in $P$. Thus, if $\beta$ is another simple closed curve on $S$, we may treat $v_{\beta}=\partial/\partial\tau_{\beta}$ and $\partial/\partial\tau_{\alpha}$ as global vector fields, even though $\tau_{\alpha}$ and $\tau_{\beta}$ are not simultaneous Fenchel--Nielsen coordinate functions. Thus, $\wap(v_{\alpha},v_{\beta})=-d\ell_{\alpha}(v_{\beta})$ measures the infinitesimal change in length under twisting along $\beta$.

For $X=X(S)$ the curve graph of $S$ and $\alpha$ an arbitrary vertex of $X$, we fix $v_{\alpha}$ to be the global vector field $\partial/\partial\tau_{\alpha}$. The following is immediate:

\begin{lemma}\label{lem:disjoint}
    Let $\alpha$ and $\beta$ be curves representing adjacent vertices of $X$. Then $\wap(v_{\alpha},v_{\beta})=0$.
\end{lemma}

We wish to show that there is a suitable point in $\TT(S)$ such that if $\alpha$ and $\beta$ are not disjoint then $\wap(v_{\alpha},v_{\beta})\neq 0$, whence we would obtain Theorem~\ref{thm:main} for the curve graph. For two intersecting simple closed curves $\alpha$ and $\beta$ represented by geodesics in a fixed hyperbolic metric, Wolpert's Cosine Formula shows that, up to a sign, \[d\ell_{\alpha}(v_{\beta})=\sum_{x\in\alpha\cap\beta}\cos\theta_x,\] where $\theta_x$ is the angle at which $\alpha$ and $\beta$ intersect at $x$. The following Lemma is probably well-known to experts, but we record a proof for the convenience of the reader.

\begin{lemma}\label{lem:intersect}
    Suppose $\alpha$ and $\beta$ are curves representing non-adjacent vertices of $X$. The analytic function $\wap(v_{\alpha},v_{\beta})$ is not identically zero on $\TT(S)$.
\end{lemma}
\begin{proof}
    Suppose the contrary, so that $\wap(v_{\alpha},v_{\beta})=-d\ell_{\alpha}(v_\beta)=0$ globally on $\TT(S)$. Fix a point $h\in \TT(S)$. We can integrate the vector field $v_\beta$ into a global flow on $\TT(S)$, whereby the time $\ell(\beta)$ map is the Dehn twist $T$ about $\beta$. Because $d\ell_{\alpha}(v_\beta)=0$, the length of the curve $\alpha$ remains constant under this flow. By the definition of the mapping class group action on $\TT(S)$, we have that for all $m\in\Z$, the curves $T^m(\alpha)$ all have the same length in the hyperbolic metric corresponding to $h$. These curves are all distinct since $\alpha$ and $\beta$ intersect. In any hyperbolic metric, there are only finitely many closed geodesic curves of length controlled by any fixed bound, which is a contradiction. The lemma now follows.
\end{proof}

Let $\alpha$ and $\beta$ be curves representing non-adjacent vertices of $X$. Because $\wap(v_{\alpha},v_{\beta})$ is an analytic function on $\TT(S)$, it is zero on a closed set with empty interior. Since $X$ is countable and because $\TT(S)$ is homeomorphic to a Euclidean space of positive dimension, the Baire Category Theorem implies the following immediately:

\begin{lemma}\label{lem:baire}
    There exists a point $h\in\TT(S)$ such that $\wap(v_{\alpha},v_{\beta})=0$ if and only if $\alpha$ and $\beta$ are adjacent in $X$. In particular, $\{v_x\}_{x\in X}$ is an $X$--adapted subset of $T_h\TT(S)$.
\end{lemma}

\begin{proof}[Proof of Theorem~\ref{thm:main}]
    That $A(X)$ embeds in $\Sp_{2\xi(S)}(\R)$ follows from Lemma~\ref{lem:baire}, Lemma~\ref{lem:trans}, and the fact that $\TT(S)$ has dimension $2\xi(S)$.

    To treat the case of clique graph $X_k$, observe that a clique of $X$ naturally corresponds to a multicurve on $S$. For each multicurve $K=\{\alpha_1,\ldots,\alpha_n\}$ and for each $i$, choose real numbers $\sigma_{K,\alpha_i}$, the totality of which are algebraically independent over the field generated by the coordinates of $\{v_x\}_{x\in X}$ and the values of the form on these vectors.
    For $K$ a multicurve as above, we set \[v_K=\sum_i \sigma_{K,\alpha_i}v_{\alpha_i}.\] If $K_1$ and $K_2$ are multicurves whose union is again a multicurve (possibly with multiplicity), then $\wap(v_{K_1},v_{K_2})=0$. If $K_1\cup K_2$ is not a multicurve then $K_1$ and $K_2$ contain curves $\alpha$ and $\beta$ respectively that intersect nontrivially. The coefficient of the product $\sigma_{K_1,\alpha}\sigma_{K_2,\beta}$ is $\wap(v_{\alpha},v_{\beta})\neq 0$, and the genericity of the choices of the $\sigma$--coefficients shows that $\wap(v_{K_1},v_{K_2})\neq 0$.

    To see why this dimension is optimal, consider a pants decomposition \[\{\alpha_1,\ldots,\alpha_{\xi(S)}\}\] for $S$, and choose dual curves $\{\beta_1,\ldots,\beta_{\xi(S)}\}$ such that $\alpha_i$ and $\beta_j$ intersect precisely when $i=j$. View these curves as vertices of the curve graph. Suppose $\rho\colon A(X)\longrightarrow \mathrm{GL}(V)$ is transvectional, so that for $x\in X$ we have $\rho(x)=I+u_x\otimes f_x$ for a suitable $u_x\in V$ and $f_x\in V^*$ with $f_x(u_x)=0$. For distinct vertices $x$ and $y$, we have $f_x(u_y)=0$ if and only if $x$ and $y$ are adjacent. To see this, suppose first that $x$ and $y$ are adjacent, in which case $u_x\otimes f_x$ and $u_y\otimes f_y$ must commute. Since \[f_x(u_y)u_x\otimes f_y=f_y(u_x)u_y\otimes f_x,\] if both sides are nonzero then $u_x$ and $u_y$ must be proportional. One immediately obtains a contradiction with the requirement that $(u_x\otimes f_x)^2=0$ for all $x$. Conversely, let $P=u_x\otimes f_x$ and $Q=u_y\otimes f_y$. Suppose $f_x(u_y)=0$ and $x$ and $y$ are nonadjacent. Then $P^2=Q^2=PQ=0$, so that any product of length at least three in $\{P,Q\}$ vanishes. Thus, the subgroup generated by $\rho(x)$ and $\rho(y)$ is contained in a nilpotent group of nilpotence degree at most two, which contradicts the faithfulness of $\rho$. Form the matrix $M=(f_x(u_y))_{x,y\in\{\alpha_i,\beta_i\}}$. Observe that $M$ is an invertible matrix of rank $2\xi(S)$; moreover, the rank of $M$ is at most the dimension of $V$, so that the dimension of $V$ is at least $2\xi(S)$.
\end{proof}

As remarked in the introduction, the computation we have done with $\wap$ and Teichm\"uller space reflects a more general phenomenon. Let $(M,\omega)$ be a finite-dimensional connected real-analytic symplectic manifold and let $\FF$ be a countable collection of nonconstant real-analytic functions on $M$. Recall that each $f\in \FF$ has a corresponding Hamiltonian vector field $X_f$, and that $\omega(X_f,X_g)=\{f,g\}$, where the bracket on the right-hand side is the Poisson bracket. The Poisson bracket of two real-analytic functions is again real-analytic and a nonzero real-analytic function cannot vanish on a nonempty open set; the same is true of the critical locus of a nonconstant analytic function. Thus, the Baire Category Theorem again implies that we may choose a point $p\in M$ such that for all $f,g\in\FF$, we have $\{f,g\}=0$ if and only if $\omega(X_f,X_g)(p)=0$. Thus, identifying $\FF$ with its commutation graph under the Poisson bracket, we have that $\{X_f(p)\mid f\in\FF\}$ furnishes an $\FF$--adapted subset of the symplectic vector space $T_pM$. Theorem~\ref{thm:poisson} now follows from Lemma~\ref{lem:trans}.

\section*{Acknowledgements}
The author is partially
supported by NSF grant DMS-2349814. This manuscript was prepared after discussions with ChatGPT Astra 6.3, which also helped with a literature search and an adversarial reading. The writing was done entirely by the author.

\end{document}